\documentclass[11pt]{amsart}
\usepackage[T1]{fontenc}
\usepackage{lmodern,amsmath,amssymb,amsthm,mathtools,enumitem}
\usepackage[expansion=false]{microtype}

\usepackage{esint}

\usepackage[hidelinks]{hyperref}

\numberwithin{equation}{section}
\theoremstyle{plain}
\newtheorem{theorem}{Theorem}[section]

\newtheorem{definition}[theorem]{Definition}
\newtheorem{lemma}[theorem]{Lemma}

\newtheorem{corollary}[theorem]{Corollary}
\newtheorem{remark}[theorem]{Remark}

\def\Ric{\mathrm{Ric}}
\def\Mcal{\mathcal{M}}
\def\diam{\mathrm{diam}}
\def\p{\partial}
\def\d{\mathrm{d}}
\def\bm{\overline{m}}
\allowdisplaybreaks[2]
\hypersetup{pdftitle={PI for Differential 1-Forms Under a Spectral Ricci Lower Bound}}
\title[One Form Spectral Ricci]{Poincar\'e Inequality for Differential $1$-Forms Under a Spectral Ricci Lower Bound}
\author{Tsz Hong Clive Jr. Chan}
\address{Department of Mathematics, University of California, Santa Barbara, CA 93106, USA}
\email{clivejrchan@ucsb.edu}
\date{December 18, 2026}
\begin{document}
\begin{abstract}
    We prove a Poincar\'e inequality for differential $1$-forms on closed manifolds with a diameter upper bound, a volume lower bound and a spectral Ricci lower bound. In particular, this proves the conjectures of Honda--Mondino \cite[Conjecture~5]{HM25} and \cite[Conjecture~5.1]{HM26} in dimensions $n\geq 3$.
\end{abstract}
\maketitle
\section{Introduction}

On a closed, connected Riemannian manifold $\left(M^n,g\right)$, the Poincar\'e inequality for functions takes the form
\[
    \left\|f-\fint_M f\right\|_2\leq C\left\|\nabla f\right\|_2
    \qquad  \forall f\in C^\infty\left(M\right).
\]
One may ask under what geometric assumptions we can take a uniform $C$. Li and Yau \cite[Theorem~7]{LY80} proved that if $\Ric_g\geq-\left(n-1\right)g$ and
$\diam_g\left(M\right)\leq D$, then one can take $C=C\left(n,D\right)$. In particular, there is no assumption on volume non-collapsing in this result.

The same question can be asked for differential $k$-forms, on which the Poincar\'e inequality takes the form
\[
    \left\|\omega-\Pi_k\omega\right\|_2^2
    \leq C_{P,k}\left(\left\|\d \omega\right\|_2^2+\left\|\delta_g\omega\right\|_2^2\right)
    \qquad \forall \omega\in\Omega^k\left(M\right),
\]
where $\Pi_k$ is the $L^2(g)$-orthogonal projection onto the space $\mathcal{H}^k(M)$ of harmonic
$k$-forms. Let $\lambda_{1,k}^{+}\left(M\right)$ be the first positive eigenvalue
of the Hodge Laplacian $\Delta_{H,k}$ on $k$-forms. The optimal choice for
$C_{P,k}$ is $\frac{1}{\lambda_{1,k}^{+}}$. This suggests that finding a uniform constant $C_{P, k}$ is equivalent to finding a uniform positive lower bound for $\lambda_{1,k}^{+}$. Gallot--Meyer \cite{GM75} obtained a sharp lower bound for
$\lambda_{1,k}^{+}\left(M\right)$ under a positive lower bound on the curvature
operator. Colbois--Courtois \cite{CC90} proved a uniform lower bound
for all $\lambda^+_{1, k}(M)$ under the assumptions
$\left|\sec_M\right|\leq K$, $\diam_g\left(M\right)\leq D$, and $\left|M\right|_g\geq v>0$, and they also found counter-examples when the volume non-collapsing condition is removed.

Under weaker assumptions on the curvature, the question becomes harder. Honda--Mondino
\cite[Theorem~2]{HM25} proved a uniform positive lower bound for
$\lambda_{1,1}^{+}\left(M\right)$ in dimensions $n\leq 4$ under the assumptions $\left|\Ric_g\right|\leq K$,
$\diam_g\left(M\right)\leq D$, and $\left|M\right|_g\geq v>0$. They conjectured that the same conclusion holds in every dimension if one replaces the two-sided Ricci bound by $\Ric_g\geq -g$. See \cite[Conjecture~5]{HM25} and \cite[Conjecture~2.6]{HM26}. In dimension two, they proved the conjecture even without the volume lower bound \cite[Proposition~2.7]{HM26}.

In this paper, we give an affirmative answer to this conjecture for $n\geq 3$. In fact, we prove the Poincar\'e inequality for $1$-forms under a spectral Ricci lower bound.

Write $\rho_g\left(x\right)=\min_{X\in S^g_x M}\Ric_g\left(X,X\right)$ and $\Delta_g=-\operatorname{div}_g\nabla_g$. A spectral Ricci lower bound is an inequality of the form $\gamma\Delta_g+\rho_g\geq \lambda$. When $\gamma=0$, this is equivalent to $\Ric_g\geq\lambda g$. For $\gamma>0$, the spectral Ricci lower bound is equivalent to a lower bound on the conformal Ricci curvature, first defined and studied by Shen--Ye \cite[Definition~1]{SY97}. See also \cite{AX24, CR21, CMMR24, ER91, HW26, Jin26, SWZ26}.

\begin{definition}
    Define $\Mcal\left(n,D,v,H,\gamma\right)$
    to be the class of smooth, closed, connected Riemannian manifolds
    $\left(M^n,g\right)$ satisfying $\diam_g\left(M\right)\leq D$, $\left|M\right|_g\geq v$, and admitting
    a positive $C^2$ function $u$ such that
    \begin{equation}\label{eq:intro-supersolution}
        \left(\gamma\Delta_g+\rho_g\right)u\geq-u,\qquad H^{-1}\leq u\leq1.
    \end{equation}
\end{definition}

In the proof of Theorem~\ref{main}, we may assume that $u$ is smooth.

\begin{theorem}[Uniform Poincar\'e inequality for $1$-forms under a spectral Ricci lower bound]\label{main}
    Let $n\geq3$, $D,v>0$, $H\geq1$, and $0\leq\gamma<\frac{n-1}{n-2}$.
    There exists $C_{P,1}=C_{P,1}\left(n,D,v,H,\gamma\right)>0$ such that for every
    $\left(M,g\right)\in\Mcal\left(n,D,v,H,\gamma\right)$ and every $\omega\in\Omega^1\left(M\right)$,
    \[
        \left\|\omega-\Pi_1\omega\right\|_2^2
        \leq C_{P,1}\left(\left\|\d \omega\right\|_2^2+\left\|\delta_g\omega\right\|_2^2\right).
    \]
\end{theorem}

\begin{corollary}[Uniform Poincar\'e inequality for $1$-forms under a Ricci lower bound, {\cite[Conjecture~5]{HM25}}]\label{cor:ricci}
    Let $n\geq3$ and $D,v>0$. If $\left(M^n,g\right)$ is a smooth, closed, connected Riemannian manifold with $\Ric_g\geq-\left(n-1\right)g$, $\diam_g\left(M\right)\leq D$ and $\left|M\right|_g\geq v$, then for every $\omega\in\Omega^1\left(M\right)$,
    \[
        \left\|\omega-\Pi_1\omega\right\|_2^2
        \leq C_{P,1}\left(n,D,v\right)\left(\left\|\d \omega\right\|_2^2+\left\|\delta_g\omega\right\|_2^2\right).
    \]
\end{corollary}
As we will see, a uniform $C_{P,1}$ has applications to the study of Betti numbers. We recall that the first Hodge--Betti number $b_{H,1}$ is the dimension of $\ker(\Delta_{H,1})$, the kernel of the Hodge Laplacian for $1$-forms. This is the multiplicity of the zero eigenvalue by definition, and from Hodge theory we know that $b_{H,1}=b_1$ on smooth manifolds, where $b_1$ is the topological first Betti number in singular homology. Under the same geometric assumptions, Honda--Mondino \cite[Conjecture~5.1]{HM26} also asked if the first Hodge--Betti number is continuous under Gromov--Hausdorff convergence. On a limit space $X$, $b_{H,1}\left(X\right)$ is the dimension of the space of harmonic $1$-forms in the sense of Gigli's calculus \cite{GigliHodge}. They also asked if $b_{H,1}(X)=b_1(X)$ for the limit space. As a consequence of our theorem, we obtain the following affirmative answer to their conjecture \cite[Conjecture~5.1]{HM26}.
\begin{theorem}\label{cor:betti}
    Let $n\geq3$ and $D,v>0$. Let $\left(M_i,g_i\right)$ be a sequence of smooth,
    closed, connected Riemannian $n$-manifolds with
    $\Ric_{g_i}\geq-\left(n-1\right)g_i$, $\diam_{g_i}\left(M_i\right)\leq D$, and
    $\left|M_i\right|_{g_i}\geq v$. Let $X$ be the Gromov--Hausdorff limit of
    $\left(M_i,g_i\right)$. Then
    \[
        b_{H,1}\left(X\right)=b_1\left(X\right)=b_1\left(M_i\right)
    \]
    for all sufficiently large $i$.
\end{theorem}

\begin{proof}
    The equality $b_1\left(X\right)=b_1\left(M_i\right)$ for all sufficiently large $i$ is already known. See Pan--Wei \cite[Corollary~7.1]{PW22} and Zamora
    \cite[Theorem~1]{Zam22}. Honda--Mondino \cite[Proposition~5.2]{HM26} proved that
    $b_1\left(M_i\right)\leq b_{H,1}\left(X\right)$ for all sufficiently large $i$.
    We prove the reverse inequality.

    Let $b=b_1\left(X\right)$ and number the eigenvalues from $1$ with multiplicities. By Honda's
    upper semicontinuity estimate \cite[Remark~4.10(ii)]{Hon17} and
    Corollary~\ref{cor:ricci},
    \[
        \lambda_{b+1}\left(\Delta_{H,1}\left(X\right)\right)
        \geq \limsup_{i\to \infty} \lambda_{b+1}(\Delta_{H,1}(M_i))
        = \limsup_{i\to\infty}\lambda^+_{1,1}\left(M_i\right)
        \geq \frac{1}{C_{P,1}\left(n,D,v\right)}>0.
    \]
    Hence $b_{H,1}\left(X\right)\leq b=b_1\left(M_i\right)$ for all sufficiently large $i$.
\end{proof}
\begin{remark}
    This was also proved by Honda \cite{honda2026spectralconvergencehodgelaplacian}, but their proof is very different from ours.
\end{remark}

Under the assumptions of Corollary~\ref{cor:betti}, the first Betti number is stable, but the fundamental group need not be. See Otsu \cite{Otsu91} and Brena \cite{Brena26}. For Ricci-flat K\"ahler examples, see Bellati--Bustamante \cite[Theorem~1.1]{BB26}.

\textbf{Organization of the paper and idea of the proof.} In Section~\ref{sec:cone}, we consider the conformal metric
$\tilde{g}=u^{2\gamma}g$ and prove an Almost Cone Theorem
(Theorem~\ref{thm:cone}) for $(M, \tilde{g})$.
In Section~\ref{sec:poincare}, we prove Theorem~\ref{main}
by contradiction.
By Hodge theory and the scalar Poincar\'e inequality, it suffices to
consider coexact $1$-forms. We find a minimizer of a weighted
$L^2$-norm of $\d \omega$ among all coexact $1$-forms $\omega$
with unit $L^2$-norm. Using the cone map estimates obtained in
Section~\ref{sec:cone}, we estimate the $L^2$-distance of the
minimizer from exact forms on small balls. This gives an upper
bound for the normalized path integrals along short loops.
On the other hand, a result of Rudd \cite{Rudd26} gives a uniform
positive lower bound for the supremum of the normalized path
integrals over all null-homologous loops. We also adapt the
technique of \cite{SWZ25} to compare normalized path integrals
over loops of different lengths. By Lemma~\ref{lem:short-loops},
we obtain a contradiction.

\section*{Disclosure of AI Use}
The author thanks ChatGPT 6.2 for assistance in refining some mathematical arguments and improving the exposition and typesetting. The author takes full responsibility for the content of this paper.
\section*{Acknowledgements}
The author would like to thank his Ph.D. advisor, Professor Guofang Wei, for her guidance, encouragement and many inspiring discussions. He is also grateful to Kelvin Lam and Wai-Ho Yeung for many interesting discussions on the role of AI in mathematical research.
\section{An Almost Cone Theorem under a Spectral Ricci Lower Bound}\label{sec:cone}
In this section, we prove an Almost Cone Theorem under a spectral
Ricci lower bound. The Almost Cone Theorem was first proved by
Cheeger--Colding \cite{CC96} under a Ricci lower bound. Since then,
there have been many generalizations. See, for example,
\cite{ABS19, Chen21, TW18, WZ13}.

One difficulty is that we do not have a uniform bound on
$\left|\d f\right|_{\tilde{g}}$, where $f=\gamma(n-2)\log u$
and $\tilde{g}=u^{2\gamma}g$, so we obtain a weighted integral
estimate for $\left|\d f\right|_{\tilde{g}}^2$ from the Riccati
inequality. Under an additional uniform pointwise bound on
$\left|\d f\right|_{\tilde{g}}$, a version of the Almost Cone
Theorem was already proved by Wang--Zhu
\cite[Proposition~4.6]{WZ13}.
The Almost Cone Theorem itself is of independent interest.
Readers who are only interested in the case of a Ricci lower
bound may proceed directly to Section~\ref{sec:poincare} and use
the cone map estimates proved by Cheeger--Colding \cite{CC96}.

One approach to proving Theorem~\ref{main} is to pass to a limit
cone and construct a primitive of the limiting bounded closed
$1$-form by integrating along radial geodesics. This motivates
the Almost Cone Theorem in this paper. See Theorem~\ref{thm:cone}.
However, this approach requires a convergence theory for
differential forms beyond the RCD setting. See
Carron--Mondello--Tewodrose \cite[Theorem~1.17]{CMT24} for
related results on Dirichlet spaces. For our purpose, the
estimates in Lemma~\ref{lem:cone} already suffice.
See Section~\ref{sec:poincare}.

From now on, let $n\geq3$ and $0\leq \gamma< \frac{n-1}{n-2}$. We notice that given $(M, g)\in \Mcal(n, D, v, H, \gamma)$, $\tilde{g}$ satisfies a $1$-Bakry--\'Emery Ricci lower bound. To be more precise, for $\gamma>0$,
\begin{equation}
    \label{eq:improve_spec}
    \Ric^1_{f, \tilde{g}}:=\Ric_{\tilde{g}}+\nabla^2_{\tilde{g}}f
    +\frac{\d f\otimes\d f}{n-1}\geq -g + \frac{\left|\d f\right|^2_{\tilde{g}}\tilde{g}}{\gamma\left(n-2\right)^2}-\frac{\d f\otimes \d f}{\left(n-1\right)\left(n-2\right)}.
\end{equation}

Unless otherwise stated, we use $\tilde{g}$ for balls, distances, lengths, covariant derivatives, pointwise inner products and norms. We take the Sobolev spaces with respect to $\tilde{g}$ and \mbox{$\d \mu=u^{2\gamma}\d V_g=e^{-f}\d V_{\tilde{g}}$}. We write $\Delta_\mu=\Delta_{\tilde{g}}+\langle\d f,\d\,\cdot\,\rangle_{\tilde{g}}$.
Hong--Wang \cite[(2.1) and Proposition~2.1]{HW26} used the same conformal metric and weighted area density in their radial comparison.
Since $e^{\frac{4f}{n-1}}\Ric^1_{f,\tilde{g}}\geq -u^{\frac{2\gamma(n-3)}{n-1}}\tilde{g}\geq-\tilde{g}$, we can apply the volume comparison in \cite[Proposition~2.2]{Ito22} and the Poincar\'e and Sobolev inequalities of Fujitani \cite[Corollary~1 and Theorem~8]{Fuj22}.

Let $r=d_{\tilde{g}}(x,\cdot)$ and let $\sigma$ be a unit-speed
minimizing geodesic with respect to $\tilde{g}$ starting from $x$.
Following Wylie--Yeroshkin \cite[Lemma~4.1]{WY16}, we define
\[
    s(t):=\int_0^t e^{-\frac{2f(\sigma(\tau))}{n-1}}\,\d \tau,
    \qquad
    m(s(t)):=-e^{\frac{2f(\sigma(t))}{n-1}}
    \Delta_\mu r(\sigma(t)).
\]
Then, in the segment domain of $x$,
\[
    \frac{\d m}{\d s}
    \leq -\frac{m^2}{n-1}
    -e^{\frac{4f}{n-1}}\Ric^1_{f,\tilde{g}}
    (\partial_r,\partial_r).
\]
Let $\bm=(n-1)\coth(s)$. Subtracting the Riccati inequality
for $m$ from the equation
\[
    \bm'=-\frac{\bm^2}{n-1}+(n-1),
\]
we obtain
\begin{align*}
    (\bm-m)'
    &\geq \frac{m^2-\bm^2}{n-1}
        +c(n,H,\gamma)\left|\d f\right|_{\tilde{g}}^2\\
    &= -2\coth(s)(\bm-m)+\frac{(\bm-m)^2}{n-1}
        +c(n,H,\gamma)\left|\d f\right|_{\tilde{g}}^2.
\end{align*}
Following Wei--Wylie \cite[(3.10)]{WW09}, we use the integrating
factor $\sinh^2(s)$ and obtain
\begin{equation}
    \label{eq:Riccati}
    \frac{\d}{\d s}\left(\sinh^2(s)(\bm-m)\right)
    \geq c(n,H,\gamma)\sinh^2(s)
    \left|\d f\right|_{\tilde{g}}^2.
\end{equation}

We begin with a weighted integral estimate for $\left|\d f\right|_{\tilde{g}}$. Compared with the integral Laplacian comparison of
Tian--Zhang--Zhang--Zhu--Zhu \cite[(2.54)--(2.55)]{TZZZZ26}
and Ye--Zhu \cite[(3.1)]{YZ26}, our argument is simpler
since the monotonicity of $J_x$ allows us to take the weight
$J_x(2R)$ outside the integral.
\begin{lemma}
    \label{lem:gradient}
    Let $\left(M, g\right)\in \Mcal\left(n, D, v, H, \gamma\right)$ and $x\in M$. Consider a unit-speed geodesic from $x$ minimizing up to length $2R$ in the conformal metric $\tilde{g}$. Let $\d \mu=A_f\d r\,\d \theta$ in polar coordinates and let $J_x:=\frac{A_f}{\sinh^{n-1}\left(s\right)}$ be the normalized weighted area density. Set $J_x=0$ at the cut time and after. Then
    \[
        J_x\left(2R\right)\int^{s\left(R\right)}_0 \sinh^2\left(s\right)\left|\d f\right|^2_{\tilde{g}}\d s \leq C\left(n, D, H, \gamma\right) R\left(J_x\left(R\right)-J_x\left(2R\right)\right).
    \]
\end{lemma}
\begin{proof}
    Fix $x\in M$. If the cut time is $2R$, then $J_x\left(2R\right)=0$ and the inequality is trivial. Otherwise, integrating \eqref{eq:Riccati} from $0$ to $s\left(L\right)$ for $0<L\leq2R$, we obtain
    \[
        \sinh^2\left(s\left(L\right)\right)\left(\bm-m\right)\left(s\left(L\right)\right)\geq c\int^{s\left(L\right)}_0 \sinh^2\left(s\right) \left|\d f\right|^2_{\tilde{g}}\d s.
    \]
    By standard calculation, $\p_s\log J=m-\bm$. Substituting this back into the inequality and integrating over $R<t<2R$, we obtain
    \[
        -\int^{2R}_R \sinh^2\left(s\left(t\right)\right)\left(\p_sJ\right)\left(t\right)\d t\geq c\int^{2R}_R J\left(t\right)\int^{s\left(t\right)}_0 \sinh^2\left(s\right)\left|\d f\right|^2_{\tilde{g}}\d s \d t.
    \]
    By the monotonicity of $J$, the comparison between $\sinh\left(t\right)$ and $t$, and the fact that the diameter of $M$ measured in $\tilde{g}$ is uniformly bounded by $D$, the lemma follows.
\end{proof}
Under a lower bound on $\Ric_{\tilde{g}}+\nabla^2_{\tilde{g}}f$ and a uniform bound on $\left\|\nabla f\right\|_\infty$, Wang--Zhu \cite{WZ13} obtained a version of Cheeger--Colding theory. Here we do not have such a uniform gradient estimate for $f$. We will show that the integral estimate in Lemma~\ref{lem:gradient} suffices for the cone map estimates. Before that, we prove a technical lemma which only requires a $1$-Bakry--\'Emery Ricci lower bound and a uniform bound on $f$.
\begin{lemma}\label{lem:density}
    Suppose $\Ric^1_{f,\tilde{g}}\geq -\left(n-1\right)e^{-\frac{4f}{n-1}}\tilde{g}$ and $-\gamma\left(n-2\right)\log H\leq f\leq0$. Let $x\in M$, $\diam_{\tilde{g}}\left(M\right)\leq D$, $0<R<\frac{1}{6}\diam_{\tilde{g}}\left(M\right)$ and $A_x\left(r\right):=\int_{S_xM}J_x\left(r,\theta\right)\,\d \theta$. Then
    \[
        \int_{S_xM}\int^{2R}_0 \sinh^{n-1}\left(s\right)\left(J_x\left(r\right)-J_x\left(2R\right)\right)\d r \d \theta \leq C\left(n, H, D, \gamma\right) R^n \left(A_x\left(R\right)-A_x\left(2R\right)\right).
    \]
\end{lemma}
\begin{proof}
    From the curvature assumption, direct calculation gives
    \[
        -\p_s \left(\sinh^2\left(s\right)\p_s J^{\frac{1}{n-1}}\right)\geq 0.
    \]
    For any $0<r<R$ and a geodesic minimizing beyond $2R$, let $s\left(r\right)\leq u\leq s\left(R\right)\leq v\leq s\left(2R\right)$. Integrating from $u$ to $v$ gives
    \[
        \sinh^2\left(v\right)\left(J^{\frac{1}{n-1}}\right)'\left(v\right)\leq \sinh^2\left(u\right)\left(J^{\frac{1}{n-1}}\right)'\left(u\right).
    \]
    Rearranging the terms and integrating with respect to $u$ from $s\left(r\right)$ to $s\left(R\right)$ and integrating with respect to $v$ from $s\left(R\right)$ to $s\left(2R\right)$, we obtain
    \[
        \left(J^{\frac{1}{n-1}}\left(R\right)-J^{\frac{1}{n-1}}\left(2R\right)\right)\int^{s\left(R\right)}_{s\left(r\right)} \frac{\d u}{\sinh^2\left(u\right)}\geq \left( J^{\frac{1}{n-1}}\left(r\right)-J^{\frac{1}{n-1}}
        \left(R\right)\right)\int^{s\left(2R\right)}_{s\left(R\right)} \frac{\d v}{\sinh^2\left(v\right)}.
    \]
    By comparing $\sinh\left(r\right)$ and $r$, we can find $C\left(n, D, H, \gamma\right)$ such that
    \[
        J^{\frac{1}{n-1}}\left(r\right)-J^{\frac{1}{n-1}}\left(2R\right)\leq \left( C\frac{R}{r}+1\right) \left(J^{\frac{1}{n-1}}\left(R\right)-J^{\frac{1}{n-1}}\left(2R\right)\right).
    \]
    Using also the monotonicity of $J$ for $R\leq r\leq2R$, we obtain for $0<r\leq2R$,
    \[
        J\left(r\right)-J\left(2R\right)\leq C\left(\frac{R}{r}\right)^{n-1}\left(J\left(R\right)-J\left(2R\right)\right).
    \]
    Multiplying both sides by $\sinh^{n-1}\left(s\right)$ and then integrating with respect to $r$ from $0$ to $2R$, we obtain
    \[
        \int^{2R}_0 \sinh^{n-1}\left(s\right)\left(J\left(r\right)-J\left(2R\right)\right)\d r\leq CR^n \left(J\left(R\right)-J\left(2R\right)\right).
    \]
    If every unit-speed geodesic from $x$ minimizes beyond $2R$, then the lemma follows from integrating both sides on $S_xM$. The problem is that given $x\in M$ and $R>0$, there might exist some $\theta\in S_xM$ such that the geodesic from $x$ in the direction $\theta$ does not minimize beyond $2R$. Let
    \[
        G=\left\{z\in B\left(x, 2R\right): \text{a minimizing geodesic from }x\text{ through }z\text{ minimizes beyond }2R\right\}.
    \]
    Then we have
    \begin{align*}
        &\quad \int_{B\left(x, 2R\right)} \sinh^{n-1}\left(s\right)\left(J\left(r\right)-J\left(2R\right)\right) \d r\,\d \theta \\
        &= \int_{B\left(x, 2R\right)\setminus G} \sinh^{n-1}\left(s\right)\left(J\left(r\right)-J\left(2R\right)\right) \d r\,\d \theta+ \int_{G} \sinh^{n-1}\left(s\right)\left(J\left(r\right)-J\left(2R\right)\right)\d r\,\d \theta \\
        &= \mu\left(B\left(x, 2R\right)\setminus G\right)+\int_{G} \sinh^{n-1}\left(s\right)\left(J\left(r\right)-J\left(2R\right)\right)\d r\,\d \theta.
    \end{align*}
    For the last line, we used the fact that $J\left(2R\right):=0$ along a geodesic not minimizing beyond length $2R$, and the definition of the measure $\mu$. By a covering argument, we can show that
    \[
        \mu\left(B\left(x, 2R\right)\setminus G\right)\leq C\mu\left(A\left(x, R, 2R\right)\setminus G\right),
    \]
    where $A\left(x,R,2R\right)=B\left(x,2R\right)\setminus\overline{B\left(x,R\right)}$.
    To see this, take a compact set $K\subset B\left(x,R\right)\setminus G$ and an open set $U\supset A\left(x,R,2R\right)\setminus G$. It suffices to show that $\mu\left(K\right)\leq C\mu\left(U\right)$.

    For any $y\in K$, let $p$ be a nearest point on $\p B\left(x,2R\right)$ to $y$. Take $z$ on a minimizing geodesic from $p$ to $y$ such that $d\left(p,z\right)=\frac{1}{4}d\left(p,y\right)$. Then
    \[
        R<2R-\frac{2R+r\left(y\right)}{4}\leq r\left(z\right)<2R.
    \]
    We claim that $z\notin G$. Otherwise,
    \[
        d\left(z,p\right)=d\left(z,\p B\left(x,2R\right)\right)=2R-r\left(z\right).
    \]
    Hence the minimizing geodesic from $x$ through $z$ passes through $p$ and minimizes beyond $p$. Since $y\notin G$, by uniqueness of geodesic continuation, $x$ lies between $z$ and $y$. Thus for any $q\in\p B\left(x,2R\right)$,
    \[
        2R+r\left(y\right)=d\left(y,p\right)\leq d\left(y,q\right)\leq 2R+r\left(y\right).
    \]
    This implies that every such $q$ lies on the same extension of a fixed minimizing geodesic from $y$ to $x$. This is impossible since $2R<\frac{1}{2}\diam_{\tilde{g}}\left(M\right)$ and hence geodesics from $x$ in an open set of directions minimize beyond $2R$.

    Now take a finite $\epsilon$-net of $\p B\left(x,2R\right)$ and choose $p$ to be a nearest point to $y$ in the net. For $\epsilon$ sufficiently small, we still have $z\in U$ for all $y\in K$. Indeed, otherwise by compactness we obtain a limiting minimizing geodesic from a nearest point on $\p B\left(x,2R\right)$ to some $y\in K$ with $z\notin U$, a contradiction.

    Fix an ordering of the net and let $K_p$ be the set of $y\in K$ for which $p$ is the first nearest point. For any other point $q$ in the net,
    \[
        d\left(z,q\right)-d\left(z,p\right)\geq d\left(y,q\right)-d\left(y,p\right)\geq0.
    \]
    Hence $p$ is also the first nearest point to $z$. In particular, the images of the $K_p$ under $y\mapsto z$ are disjoint. We use polar coordinates centered at each $p$ and neglect the cut loci. By the monotonicity of $J_p$ and the comparison between $\sinh\left(s\right)$ and $r$, we obtain
    \begin{align*}
            \mu\left(K\right)
        &=\sum_p\int_{K_p}A_f\left(r,\theta\right)\d r\,\d \theta\\
        &\leq C\sum_p\int_{K_p}A_f\left(\frac{r}{4},\theta\right)\frac{\d r}{4}\,\d \theta
            \leq C\mu\left(U\right).
    \end{align*}
    By the regularity of $\mu$ and the monotonicity of $J_x$,
    \begin{align*}
            \mu\left(B\left(x,2R\right)\setminus G\right)
        &\leq C\mu\left(A\left(x,R,2R\right)\setminus G\right)\\
        &\leq CR^n\left(A_x\left(R\right)-A_x\left(2R\right)\right).
    \end{align*}
    This finishes the proof.
\end{proof}
From Lemmas~\ref{lem:gradient} and~\ref{lem:density}, we can prove an almost cone theorem for $\Mcal\left(n, D, v, H, \gamma\right)$. Recall that in Cheeger--Colding theory \cite{CC96}, the cone map is constructed from a Poisson replacement of the squared radial distance function. We start by estimating the difference between the weighted Laplacian of $\frac{r^2}{2}$ and $-n$, where $r$ is the radial distance with respect to the conformal metric and $n$ is the dimension. On Euclidean space with constant weight, this difference is $0$.
\begin{lemma}
    \label{lem:poisson}
    Let $\left(M, g\right)\in \Mcal\left(n, D, v, H, \gamma\right)$, $x\in M$ and $0<R\leq\overline{R}$, where $\overline{R}=\overline{R}\left(n,D,v,H,\gamma\right)>0$ is chosen so that $\overline{R}<\min\left\{1,\frac{1}{6}\diam_{\tilde{g}}\left(M\right)\right\}$. Then for all $\varphi\in W^{1,2}_0\left(B\left(x, 2R\right)\right)$,
    \[
        \left|\left\langle\Delta_\mu\left(\frac{r^2}{2}\right)+n,\varphi\right\rangle\right|\leq CR^{1+\frac{n}{2}}\sqrt{A_x\left(R\right)-A_x\left(2R\right)+R^4} \left\|\d \varphi\right\|_{L^2\left(\tilde{g}, \d \mu\right)}.
    \]
\end{lemma}
\begin{proof}
    We extend $\varphi$ by zero. The left-hand side is $\left|I+II\right|$, where
    \begin{align*}
            \int_M \left(\left\langle \nabla \varphi, r\nabla r \right\rangle + n \varphi \right)\d \mu
        &= \int_M \left(r\p_r\varphi + n\varphi \right)\d \mu\\
        &= \int_M \frac{\p_r\left(r^n\varphi\right)}{r^{n-1}}\d \mu\\
        &= \int_M \p_r\left(r^n\varphi\right) \left(\frac{\sinh\left(s\right)}{r}\right)^{n-1}J\left(r\right)\d r \d \theta\\
        &= \int_M \p_r\left(r^n\varphi\right) \left(\frac{\sinh\left(s\right)}{r}\right)^{n-1}\left(J\left(r\right)-J\left(2R\right)\right)\d r \d \theta\\
        &\quad + \int_M \p_r\left(r^n\varphi\right)\left(\frac{\sinh\left(s\right)}{r}\right)^{n-1}J\left(2R\right)\d r \d \theta\\
        &:= I+II.
    \end{align*}
    Since $0\leq J(2R)\leq J(r)$ for $0<r\leq 2R$, Cauchy--Schwarz and Lemma~\ref{lem:density} give
    \begin{align*}
        \left|I\right|&=\left| \int_M \frac{\p_r\left(r^n\varphi\right)}{r^{n-1}}\frac{J\left(r\right)-J\left(2R\right)}{J\left(r\right)}\sinh^{n-1}\left(s\right)J\left(r\right)\d r \d \theta\right|\\
        &\leq \left\|\frac{\p_r\left(r^n\varphi\right)}{r^{n-1}}\right\|_{L^2\left(\tilde{g}, \d \mu\right)}\left( \int_{B\left(x, 2R\right)} \left(\frac{J\left(r\right)-J\left(2R\right)}{J\left(r\right)}\right)^2 \d \mu \right)^{\frac{1}{2}}\\
        &\leq CR\left\|\d \varphi \right\|_{L^2\left(\tilde{g}, \d \mu\right)}\left( \int_{B\left(x, 2R\right)} \sinh^{n-1}\left(s\right)\left(J\left(r\right)-J\left(2R\right)\right)\d r \d \theta\right)^{\frac{1}{2}}\\
        &\leq CR^{1+\frac{n}{2}}\sqrt{A_x\left(R\right)-A_x\left(2R\right)} \left\|\d \varphi\right\|_{L^2\left(\tilde{g}, \d \mu\right)}.
    \end{align*}
    For the second term, we will use volume comparison $J\left(2R\right)r^{n-1}\leq J\left(r\right)\sinh^{n-1}\left(s\right)=A_f\left(r\right)$ for $0<r\leq 2R$. Starting with integration by parts with respect to $\p_r$, we obtain
    \begin{align*}
        \left|II\right|&= \left(n-1\right)\left|\int_M J\left(2R\right)\varphi \sinh^{n-2}\left(s\right)\left(r\cosh\left(s\right)s'-\sinh\left(s\right)\right)\d r\,\d \theta\right|\\
        &\leq \left(n-1\right)\int_M J\left(2R\right)\left|\varphi\right| \sinh^{n-2}\left(s\right)\left|\int^r_0\p_\tau \left(\tau\cosh\left(s\left(\tau\right)\right)s'\left(\tau\right)-\sinh\left(s\left(\tau\right)\right)\right)\d \tau \right|\d r\,\d \theta\\
        &\leq C\int_M J\left(2R\right)\left|\varphi\right| r^{n-\frac{3}{2}}\left(\int^r_0 \tau^2\left(\tau^2+\left|\d f\right|^2_{\tilde{g}}\right)\d \tau\right)^{\frac{1}{2}}\d r \d \theta\\
        &\leq C\left\|\varphi\right\|_{L^2\left(\tilde{g}, \d \mu\right)}\left(\int_{S_xM}\int^{2R}_0 J\left(2R\right)r^{n-2}\int^r_0 \tau^2 \left(\tau^2+\left|\d f\right|_{\tilde{g}}^2\right)\d \tau \d r \d \theta \right)^{\frac{1}{2}}.
    \end{align*}
    For $J(2R)>0$, we use Lemma~\ref{lem:gradient} on $(0,R)$ and the integrated inequality in its proof on $(R,2R)$ to obtain
    \begin{align*}
        &\quad J(2R)\int_0^{2R} r^{n-2}\int_0^r \tau^2|\d f|^2\,\d \tau\,\d r\\
        &\leq CR^{n-1}J(2R)\int_0^R \tau^2|\d f|^2\,\d \tau
            +CR^{n-2}\int_R^{2R}r^2(-J'(r))\,\d r\\
        &\leq CR^n\left(J(R)-J(2R)\right).
    \end{align*}
    The term with $\tau^4$ contributes at most $CR^{n+4}$ under the square root. Thus
    \[
        |II|\leq CR^{1+\frac{n}{2}}\left\|\d \varphi\right\|_{L^2(\tilde{g},\d \mu)}
        \sqrt{A_x(R)-A_x(2R)+R^4}
    \]
    by the Poincar\'e inequality \cite[Corollary~1]{Fuj22} on $B(x,3R)$, since the zero extension of $\varphi$ vanishes on an annulus of uniformly positive relative measure.
\end{proof}
We now apply Lemma~\ref{lem:poisson} to derive the cone map estimates.
\begin{lemma}[Cone Map Estimates]\label{lem:cone}
    Let $\left(M, g\right)\in \Mcal\left(n, D, v, H, \gamma\right)$, $x\in M$, $0<R\leq\overline{R}$ and $R<L\leq 2R$. We define $h$ to be the solution to the Dirichlet problem
    \[
        \begin{cases}
            \Delta_\mu h=-n & \text{on } B\left(x, L\right),\\
            h=\frac{L^2}{2} & \text{on } \p B\left(x, L\right).
        \end{cases}
    \]
    Here $h-\frac{r^2}{2}\in W^{1,2}_0\left(B\left(x,L\right)\right)$.
    Then the following estimates hold.
    \begin{enumerate}
        \item $\left\|\nabla \left(h-\frac{r^2}{2}\right)\right\|_{L^2\left(B\left(x,L\right),\tilde{g},\d \mu\right)}\leq CR^{1+\frac{n}{2}}\sqrt{A_x\left(R\right)-A_x\left(2R\right)+R^4}$.
        \item $\left\|h-\frac{r^2}{2}\right\|_{L^2\left(B\left(x,L\right),\tilde{g},\d \mu\right)}\leq CR^{2+\frac{n}{2}}\sqrt{A_x\left(R\right)-A_x\left(2R\right)+R^4}$.
        \item On $B\left(x,\frac{L}{2}\right)$, $\left|\nabla h\right|\leq CR$ and
            $
            \left|h-\frac{r^2}{2}\right|\leq CR^2\left(A_x\left(R\right)-A_x\left(2R\right)+R^4\right)^{\frac{1}{n+2}}$.
        \item For any $0<b<1$,
            \[
            \int_{B\left(x,bL\right)}\left(\left|\nabla^2 h-\tilde{g}\right|^2+\left|\d f\right|^2\left|\d h\right|^2\right)\d \mu
            \leq C_bR^n\sqrt{A_x\left(R\right)-A_x\left(2R\right)+R^4}.
            \]
    \end{enumerate}
\end{lemma}

\begin{proof}
    \ 
    \begin{enumerate}
        \item Using integration by parts and Lemma~\ref{lem:poisson}, let $\varphi \to h-\frac{r^2}{2}$ in $W^{1,2}_0\left(B\left(x, L\right)\right)$.
        \item By the Poincar\'e inequality, $\left\|h-\frac{r^2}{2}\right\|^2_{L^2\left(B\left(x,L\right),\tilde{g},\d \mu\right)}$ can be estimated by using item (1).
        \item By the identity in (4) below, before using (3), and \eqref{eq:improve_spec},
            \begin{align*}
            &\quad -\frac{1}{2}\Delta_\mu\left|\d h\right|^2+\frac{\left\langle\d f,\d \left|\d h\right|^2\right\rangle}{n-1}\\
            &\geq c\left|\d f\right|^2\left|\d h\right|^2-C\left|\d h\right|^2+n+\frac{2n}{n-1}\left\langle\d f,\d h\right\rangle
                \geq -C\left(1+\left|\d h\right|^2\right).
            \end{align*}
            Applying Moser iteration \cite{SC02} to $\left|\d h\right|^2+R^2$ with respect to $e^{\frac{2f}{n-1}}\d \mu$ and using (1), we have, for any $0<L'<L$,
            \[
            \sup_{B\left(x,L'\right)}\left|\d h\right|^2\leq C_{L'/L}\fint_{B\left(x,L\right)}\left(\left|\d h\right|^2+R^2\right)\d \mu\leq C_{L'/L} R^2.
            \]
            Averaging $h-\frac{r^2}{2}$ on balls of radius $tR$ centered in $B\left(x,L'\right)$, $0<t<\frac{L-L'}{2L}$, we obtain by (2) and the gradient estimate on $B\left(x,\frac{L+L'}{2}\right)$
            \[
            \left|h-\frac{r^2}{2}\right|\leq C_{L'/L}R^2\left(t+t^{-\frac{n}{2}}\sqrt{A_x\left(R\right)-A_x\left(2R\right)+R^4}\right).
            \]
            Choosing $t$ comparable to $\left(A_x\left(R\right)-A_x\left(2R\right)+R^4\right)^{\frac{1}{n+2}}$, with constant depending on $\frac{L'}{L}$, gives (3), also on $B\left(x,L'\right)$ with constant $C_{L'/L}$.
        \item The Hessian estimate is the hardest and requires our previous lemma. We begin with a calculation for $\Delta_\mu$. This step is similar to Cheeger--Colding's proof of their almost cone theorem \cite{CC96}.
            \[
            \Delta_\mu \left(\left|\nabla h\right|^2_{\tilde{g}}-2h\right)= \Delta_\mu\left|\nabla h\right|^2_{\tilde{g}}+2n= 2n-2\left|\nabla^2h\right|^2 - 2\Ric^1_{f}\left(\nabla h, \nabla h\right)+\frac{2\left\langle \d f, \d h\right\rangle^2}{n-1}.
            \]
            Here and below we write $\Ric^1_f$ for $\Ric^1_{f,\tilde{g}}$.
            For $\varphi$ compactly supported in $B\left(x,L\right)$, integration by parts gives
            \[
            \int_{B\left(x, L\right)}\varphi \Delta_\mu\left(\left|\nabla h\right|^2_{\tilde{g}}-2h\right)\d \mu = 2\int_{B\left(x, L\right)}\left(\nabla^2h-\tilde{g}\right)\left(\nabla \varphi, \nabla h\right)\d \mu.
            \]
            Using $\operatorname{tr}_{\tilde{g}}\nabla^2h=n+\left\langle\d f,\d h\right\rangle$ and completing the square, we obtain
            \begin{align*}
            &\quad -\frac{1}{2}\Delta_\mu\left(\left|\d h\right|^2-2h\right)
                +\frac{\left\langle\d f,\d \left(\left|\d h\right|^2-2h\right)\right\rangle}{n-1}\\
            &=\left|\nabla^2h-\tilde{g}
                +\frac{\d h\otimes\d f-\left\langle\d f,\d h\right\rangle\tilde{g}}{n-1}\right|^2
                +2\left\langle\d f,\d h\right\rangle\\
            &\quad+\Ric^1_f\left(\nabla h,\nabla h\right)
                -\frac{\left|\d f\right|^2\left|\d h\right|^2-\left\langle\d f,\d h\right\rangle^2}{\left(n-1\right)^2}\\
            &\geq c\left(\left|\nabla^2h-\tilde{g}\right|^2+\left|\d f\right|^2\left|\d h\right|^2\right)
                -C\left(R^2+\min\left\{1,R\left|\d f\right|\right\}\right)
            \end{align*}
            on $B\left(x,\frac{L+L'}{2}\right)$ by \eqref{eq:improve_spec}, (3) and Young's inequality. Here and below $C$ may depend on $L'/L$.
            For $A_x\left(R\right)-A_x\left(2R\right)+R^4$ sufficiently small, take a cut-off $\varphi$ compactly supported in $B\left(x,\frac{L+L'}{2}\right)$, depending there on $\frac{h}{R^2}$, equal to $1$ on $B\left(x,L'\right)$, with $R\left|\d \varphi\right|+R^2\left|\Delta_\mu\varphi\right|\leq C$.
            Multiplying by $\varphi^2 e^{\frac{2f}{n-1}}$ and integrating by parts twice, we use $\left|\left\langle\d f,\d \varphi\right\rangle\right|\leq CR^{-2}\left|\d f\right|\left|\d h\right|$ and $\left|\,\left|\d h\right|^2-2h\right|\leq CR^2$. By Young's inequality,
            \begin{align*}
            &\quad\int_{B\left(x,L\right)}\varphi^2\left(\left|\nabla^2h-\tilde{g}\right|^2+\left|\d f\right|^2\left|\d h\right|^2\right)\d \mu\\
            &\leq C\int_{B\left(x,\frac{L+L'}{2}\right)}
                \left(R^2+\min\left\{1,R\left|\d f\right|\right\}+\frac{\left|\,\left|\d h\right|^2-2h\right|}{R^2}\right)\d \mu\\
            &\leq CR^n\sqrt{A_x\left(R\right)-A_x\left(2R\right)+R^4}
            \end{align*}
            by (1)--(2) and Lemmas~\ref{lem:gradient}--\ref{lem:density}. Indeed, for the middle term, split $J\left(r\right)=\left(J\left(r\right)-J\left(2R\right)\right)+J\left(2R\right)$. For the first part use Lemma~\ref{lem:density}. For the second part integrate the inequality in the proof of Lemma~\ref{lem:gradient} over $\left(1+\frac{L'}{L}\right)R<t<2R$ to get
            \[
            J\left(2R\right)\int_0^{\left(1+\frac{L'}{L}\right)R}r^2\left|\d f\right|^2\d r\leq C R\left(J\left(R\right)-J\left(2R\right)\right)
            \]
            and apply Cauchy--Schwarz, using $n\geq3$.
            Otherwise, one integration by parts with a distance cut-off and Young's inequality give the bound $CR^n$.
    \end{enumerate}
\end{proof}
Taking $L=2R$ in Lemma~\ref{lem:cone} and using the segment inequality
of Ito \cite[Theorem~2.4]{Ito22}, we obtain the following theorem
by the standard argument of Cheeger--Colding \cite[Section~4]{CC96}
and Tian--Wang \cite[Section~4]{TW18}.
\begin{theorem}[Almost volume cone implies almost metric cone]\label{thm:cone}
    Consider $\left(M,\tilde{g},\mu\right)$ as defined above for $\left(M,g\right)\in\Mcal\left(n,D,v,H,\gamma\right)$. For every $\epsilon>0$, there exists $\delta=\delta\left(n,D,v,H,\gamma,\epsilon\right)>0$ such that for all $x\in M$ and $0<R\leq\min\left\{\overline{R},\delta\right\}$ with
    $A_x\left(R\right)-A_x\left(2R\right)<\delta$, we have
    \[
        d_{GH}\left(\overline{B\left(x,R\right)},\overline{B\left(o,R\right)}\right)<\epsilon,
    \]
    where $o$ is the vertex of a metric cone over a compact length space of diameter at most $\pi$. Here $d_{GH}$ is the pointed Gromov--Hausdorff distance with base points $x$ and $o$ and both ambient distances divided by $R$.
\end{theorem}
\section{Uniform Poincar\'e Inequality for one-forms}\label{sec:poincare}
In this section we prove Theorem~\ref{main} by contradiction.
The key idea is to use the Poisson replacement of $\frac{r^2}{2}$
from Section~\ref{sec:cone} to construct a weight in the $L^2$-distance between
coexact $1$-forms and exact forms on small balls. By Moser iteration, we obtain an upper bound for the
$L^\infty$-distance on smaller balls. Since the integral of
an exact form along any loop vanishes, this gives an upper
bound for the normalized integrals along short loops. On the other hand, a theorem of Rudd \cite[Lemmas~1.4 and~1.5]{Rudd26} gives a uniform
positive lower bound for the supremum of the normalized integrals
over all null-homologous loops. We pass this lower bound to short
loops and derive a contradiction.

Rudd states the following result for oriented manifolds. In the nonorientable case we apply it on the orientation double cover.
\begin{lemma}[Rudd, {\cite[Lemmas~1.4 and~1.5]{Rudd26}}]
    \label{lem:rudd}
    Let $\left(M,g\right)$ be a closed, connected Riemannian manifold and let $\omega\in\Omega^1\left(M\right)$ be coexact. Then
    \[
        \frac{\left\|\omega\right\|_{L^2\left(g\right)}}{\sqrt{\left|M\right|_g}}
        \leq \sup_{\left[\sigma\right]=0\text{ in }H_1\left(M;\mathbb{R}\right)}
        \frac{\left|\int_\sigma\omega\right|}{\ell_g\left(\sigma\right)},
    \]
    where the supremum is over nonconstant Lipschitz loops.
\end{lemma}

The loops in Lemma~\ref{lem:rudd} need not be short. To apply our local estimate, we compare their integrals with those along short loops, following the proofs of Sun--Wang--Zhang \cite[Lemmas~3.2 and~3.6]{SWZ25}.
\begin{lemma}\label{lem:short-loops}
    Let $\left(M_i,g_i\right)\in\Mcal\left(n,D,v,H,\gamma\right)$ and $\omega_i\in\Omega^1\left(M_i\right)$. For Lipschitz loops $\sigma$ in $M_i$, let $\ell\left(\sigma\right)=\ell_{\tilde{g}_i}\left(\sigma\right)$ and set
    \[
        P_i\left(t\right):=\sup_{0<\ell\left(\sigma\right)\leq t}\frac{\left|\int_\sigma\omega_i\right|}{\ell\left(\sigma\right)}.
    \]
    For a sufficiently small $\overline{R}(n, D, v, H, \gamma)>0$, there exists $K(n, D, v, H, \gamma)\geq1$ such that
    \[
        P_i\left(2t\right)\leq KP_i\left(t\right)\quad\left(0<t\leq \overline{R}\right),\qquad
        \sup_{\substack{\left[\sigma\right]=0\text{ in }H_1\left(M_i;\mathbb{R}\right)\\\ell\left(\sigma\right)>0}}
        \frac{\left|\int_\sigma\omega_i\right|}{\ell\left(\sigma\right)}
        \leq KP_i\left(\overline{R}\right).
    \]
\end{lemma}
\begin{proof}
    We omit the subscript $i$. Since we have weighted volume comparison, the proof  of \cite[Lemma~3.2]{SWZ25} extends to $(M, \tilde{g})$ and there exists a uniform constant $Q>1$ such that for any
    loop $\sigma$ based at $x$ with $\ell(\sigma)\leq 2t$,
    \[
        [\sigma]=0\quad\text{in }H_1(B(x,Qt);\mathbb{R})
    \]
    for all $0<t\leq\overline{R}$.
    Indeed, take $4m<Q$ and $Q\overline{R}\leq1$. If the lifts of $\sigma^0,\ldots,\sigma^m$ from $\tilde{x}$ in the universal cover of $B(x,Qt)$ have distinct endpoints, then lifting the minimizing segments from $x$ to $B(x,Qt/4)$ outside the cut locus gives
    \[
        (m+1)c(Qt)^n\leq(m+1)\mu(B(x,Qt/4))
        \leq\tilde{\mu}(B(\tilde{x},3Qt/4))\leq C(Qt)^n,
    \]
    since $2mt+Qt/4<3Qt/4$. Thus for $m>C/c$ two endpoints coincide and some positive power of $\sigma$ is contractible in $B(x,Qt)$.

    Following the proof of \cite[Lemma~3.6]{SWZ25}, take a maximal
    $\frac{t}{20}$-separated set in $B(x,Qt)$ for the first
    inequality and in $M$ with $t=\overline{R}$ for the second.
    Its cardinality is uniformly bounded by volume comparison.
    Join each pair of vertices at distance at most $\frac{t}{5}$
    by a fixed minimizing geodesic.

    We may assume $\ell(\sigma)>t$. Divide $\sigma$ into
    $N\leq C(n, D, v, H, \gamma)\frac{\ell(\sigma)}{t}$ arcs of length at most
    $\frac{t}{20}$ and join each division point to a nearest
    vertex. This gives a polygon $P$ and $N$ loops $\sigma_j$
    of length at most $t$. By the subdivision argument in
    \cite[Lemma~3.6]{SWZ25}, mapping the vertices of a sufficiently
    fine filling to nearest vertices, we have
    \[
        P=\sum_k a_k\partial T_k
    \]
    as a simplicial $1$-chain, where each triangle $T_k$ has
    perimeter at most $\frac{3t}{5}$. Indeed, after subdivision to diameter at most $\frac{t}{20}$, the projected edges and the diagonals on each boundary arc have length at most $\frac{t}{20}+\frac{t}{20}+\frac{t}{20}=\frac{3t}{20}<\frac{t}{5}$. Since the number of vertices is uniformly bounded, there are
    only finitely many possible boundary matrices. Hence we may
    choose $a_k$ such that
    \[
        \sum_k|a_k|\leq CN.
    \]
    By cancellation of oriented edges,
    \begin{align*}
            \left|\int_\sigma\omega\right|
        &=\left|\sum_{j=1}^N\int_{\sigma_j}\omega
            +\sum_k a_k\int_{\partial T_k}\omega\right|\\
        &\leq\left(N+\sum_k|a_k|\right)tP(t)\\
        &\leq C\ell(\sigma)P(t).
    \end{align*}
    This proves both inequalities.
\end{proof}
Before we prove Theorem~\ref{main}, we provide the following technical lemma, which demonstrates how the cone map is used in the construction of a weighted measure. The Hessian estimate in Lemma~\ref{lem:cone} is needed in the proof.
\begin{lemma}\label{weighted}
    Let $\left(M, g\right)\in \Mcal\left(n, D, v, H, \gamma\right)$, $x\in M$, $0<R\leq \overline{R}$ and $0<\theta<\frac{1}{4}$. Let $h$ be the Poisson replacement of $\frac{r^2}{2}$ on $B\left(x, 2R\right)$. Let $\omega\in \Omega^1\left(M\right)$.

    Then, for any $F\in W^{1,2}\left(B\left(x, R\right)\right)$ that minimizes $\int_{B\left(x, R\right)}\left|\omega- \d F\right|^2 e^{-\frac{h}{\left(\theta R\right)^2}}\d \mu$, for any Lipschitz cut-off function $0\leq \rho\leq 1$ compactly supported in $B\left(x, R\right)$, and for all integers $N\geq 1$, we have
    \begin{align*}
        &\int\rho^{2N}\left|\omega-\d F\right|^2e^{-\frac{h}{\left(\theta R\right)^2}}\,\d \mu\\
        &\leq C\left(\theta R\right)^2\int\left(\left(\left|\d \left(\rho^N\right)\right|^2+\rho^{2N}\right)\left|\omega-\d F\right|^2+\rho^{2N}\left|\d \omega\right|^2\right)e^{-\frac{h}{\left(\theta R\right)^2}}\,\d \mu\\
        &\quad+C\int\rho^{2N}\left(\left|\nabla^2 h-\tilde{g}\right|+\left|\d f\right|\,\left|\d h\right|\right)\left|\omega-\d F\right|^2e^{-\frac{h}{\left(\theta R\right)^2}}\,\d \mu .
    \end{align*}
\end{lemma}
\begin{proof}
    Let $\varphi=\frac{h}{(\theta R)^2}$, $\eta=\omega-\d F$ and $\d \nu=e^{-\varphi}\d \mu$.
    Let $\delta_\nu$ be the formal adjoint of $\d$ with respect to $\tilde{g}$ and $\d \nu$, and set $\Delta_\nu=\delta_\nu\d$ on functions.
    By the first variation, $\delta_\nu\eta=0$ in $B(x,R)$. Hence
    \[
        \operatorname{tr}_{\tilde{g}}\nabla\eta=\langle\d f+\d \varphi,\eta\rangle.
    \]

    Since $e^{\frac{2f}{n-1}}$ is uniformly bounded above and below by positive constants,
    \begin{align*}
            \int\rho^{2N}|\omega-\d F|^2e^{-\frac{h}{(\theta R)^2}}\d \mu
        &\leq C\int\rho^{2N}|\eta|^2e^{\frac{2f}{n-1}}\d \nu\\
        &=C(\theta R)^2\int\rho^{2N}\nabla^2\varphi(\eta,\eta)e^{\frac{2f}{n-1}}\d \nu
            +C\int\rho^{2N}(\tilde{g}-\nabla^2h)(\eta,\eta)e^{\frac{2f}{n-1}}\d \nu.
    \end{align*}
    Completing the square, we have
    \begin{align*}
        &\quad |\nabla\eta|^2+\frac{2}{n-1}\nabla_j\eta_k\,\eta_j f_k
            -\frac{\langle\d f,\eta\rangle^2}{n-1}\\
        &=\left|\nabla\eta+\frac{\eta\otimes\d f-\langle\d f,\eta\rangle\tilde{g}}{n-1}\right|^2
            -\frac{|\d f|^2|\eta|^2-\langle\d f,\eta\rangle^2}{(n-1)^2}
            +\frac{2\langle\d f,\eta\rangle\langle\d \varphi,\eta\rangle}{n-1}.
    \end{align*}
    For $\gamma>0$, by \eqref{eq:improve_spec},
    \begin{align*}
        &\quad\Ric^1_f(\eta,\eta)-\frac{|\d f|^2|\eta|^2-\langle\d f,\eta\rangle^2}{(n-1)^2}\\
        &\geq\left(\frac{1}{\gamma(n-2)^2}-\frac{1}{(n-1)(n-2)}\right)|\d f|^2|\eta|^2-C|\eta|^2.
    \end{align*}
    The coefficient is positive since $\gamma<\frac{n-1}{n-2}$. For $\gamma=0$, $\d f=0$.
    By Lott's weighted Bochner formula \cite[(2.10)]{Lott03} and integration by parts,
    \begin{align*}
        &\quad \int\rho^{2N}\nabla^2\varphi(\eta,\eta)e^{\frac{2f}{n-1}}\d \nu \\
        &=\int\rho^{2N}\biggl(\langle\delta_\nu\d \eta,\eta\rangle
            -\frac{1}{2}\Delta_\nu|\eta|^2-|\nabla\eta|^2-\Ric^1_f(\eta,\eta)
            +\frac{\langle\d f,\eta\rangle^2}{n-1}\biggr)e^{\frac{2f}{n-1}}\d \nu\\
        &=\int\left\langle\d \eta,\d \left(\rho^{2N}e^{\frac{2f}{n-1}}\eta\right)\right\rangle\d \nu
            -\frac{1}{2}\int\left\langle\d \left(\rho^{2N}e^{\frac{2f}{n-1}}\right),\d|\eta|^2\right\rangle\d \nu\\
        &\quad-\int\rho^{2N}\left(|\nabla\eta|^2+\Ric^1_f(\eta,\eta)
            -\frac{\left\langle\d f,\eta\right\rangle^2}{n-1}\right)e^{\frac{2f}{n-1}}\d \nu\\
        &=\int\rho^{2N}|\d \omega|^2e^{\frac{2f}{n-1}}\d \nu
            -2\int\rho^N\nabla_j\eta_k\,\eta_j\nabla_k(\rho^N)e^{\frac{2f}{n-1}}\d \nu\\
        &\quad-\int\rho^{2N}\left(|\nabla\eta|^2+\frac{2}{n-1}\nabla_j\eta_k\,\eta_j f_k
            +\Ric^1_f(\eta,\eta)-\frac{\left\langle\d f,\eta\right\rangle^2}{n-1}\right)e^{\frac{2f}{n-1}}\d \nu\\
        &\leq C\int\rho^{2N}|\d \omega|^2\d \nu+C\int\rho^N|\d(\rho^N)||\nabla\eta||\eta|\d \nu\\
        &\quad-c\int\rho^{2N}\left(|\nabla\eta|^2+|\d f|^2|\eta|^2\right)\d \nu
            +C\int\rho^{2N}(1+|\d f||\d \varphi|)|\eta|^2\d \nu\\
        &\leq C\int\left(|\d(\rho^N)|^2|\eta|^2+\rho^{2N}|\d \omega|^2
            +\rho^{2N}(1+|\d f||\d \varphi|)|\eta|^2\right)\d \nu,
    \end{align*}
    where we used the preceding estimates and Young's inequality.
    The result follows since $(\theta R)^2\d \varphi=\d h$.
\end{proof}
We can now prove Theorem~\ref{main}. By the monotonicity of $A_x$, for fixed $0<\theta<\frac{1}{2}$, $A_x\left(R\right)-A_x\left(2R\right)$ is small at all but a uniformly bounded number of the scales $R=\theta^j$, $j\geq0$.

We restate the theorem below for convenience.
\begin{theorem}
    Let $\left(M, g\right)\in \Mcal\left(n, D, v, H, \gamma\right)$ and let $\Pi_1$ be the $L^2\left(g\right)$-projection onto the harmonic $1$-forms. For every $\omega\in \Omega^1\left(M\right)$,
    \[
        \left\|\omega-\Pi_1\omega\right\|^2_{L^2\left(g\right)}\leq C\left(n, D, v, H, \gamma\right)\left(\left\|\d \omega\right\|^2_{L^2\left(g\right)}+\left\|\delta_g\omega\right\|^2_{L^2\left(g\right)}\right).
    \]
\end{theorem}
\begin{proof}
    Suppose otherwise. For some $n,D,v,H,\gamma$ there is a sequence $\left(M_i,g_i\right)\in\Mcal\left(n,D,v,H,\gamma\right)$ with $\lambda^+_{1,1}\left(M_i\right)\to 0$.
    By Fujitani \cite[Corollary~1]{Fuj22} on $B_{\tilde{g}_i}(x,2D)=M_i$ and $H^{-1}\leq u_i\leq1$,
    \[
        \inf_{a\in\mathbb{R}}\int_{M_i}|F-a|^2\,\d V_{g_i}
        \leq C\inf_{a\in\mathbb{R}}\int_{M_i}|F-a|^2\,\d \mu_i
        \leq C\int_{M_i}|\d F|_{g_i}^2\,\d V_{g_i}.
    \]
    Hence for large $i$ the first positive eigenvalue on $1$-forms is attained on coexact forms. By Hodge theory and $H^{-1}\leq u_i\leq1$,
    \[
        \lambda_i:=\min_{\substack{\omega\perp\ker\d\\\left\|\omega\right\|_{L^2\left(g_i\right)}=1}}\int_{M_i} e^{\frac{2f_i}{n-1}}\left|\d \omega\right|^2_{\tilde{g}_i}\d \mu_i
        \leq C\lambda^+_{1,1}\left(M_i\right)\to0
    \]
    for all sufficiently large $i$, where $f_i$ and $\mu_i$ are defined as before and orthogonality is taken in $L^2(g_i)$. By elliptic theory, the minimum is attained by some $\omega_i\in\Omega^1\left(M_i\right)$, so
    \[
        \lambda_i=\int_{M_i}e^{\frac{2f_i}{n-1}}\left|\d \omega_i\right|^2_{\tilde{g}_i}\d \mu_i.
    \]
    By orthogonality to exact forms and the first variation, respectively, we obtain
    \[
        \delta_{g_i}\omega_i=0,\qquad
        \delta_{g_i}\left(u_i^{-\frac{2\gamma}{n-1}}\d \omega_i\right)=\lambda_i\omega_i.
    \]
    We first estimate the $L^2$ distance of $\omega_i$ from exact forms on a ball. Let
    \[
        D_i\left(x, R\right):= \min_{F\in W^{1,2}\left(B_{\tilde{g}_i}\left(x, R\right)\right)}\left\|\omega_i-\d F\right\|_{L^2\left(B_{\tilde{g}_i}\left(x, R\right),\tilde{g}_i,\d \mu_i\right)}
    \]
    for any $x\in M_i$ and $0<R\leq 1$. Taking $F=0$ gives $D_i\left(x,R\right)\leq\left\|\omega_i\right\|_{L^2\left(g_i\right)}=1$.

    To pass from the $L^2$ estimate to integrals along loops, we need an interior $L^\infty$ estimate for $\omega_i-\d F$. Fix $i$ sufficiently large that $\lambda_i\leq1$. For convenience, we omit the subscript $i$. All constants below are independent of $i$. For $0<R\leq\overline{R}$ and $0<\theta<\frac{1}{4}$, let $h$ be as in Lemma~\ref{lem:cone} with $L=2R$. Take $\varphi=\frac{h}{\left(\theta R\right)^2}$ or $\varphi=0$ and let $F$ minimize $\int_{B\left(x,R\right)}\left|\omega-\d F\right|^2e^{-\varphi}\d \mu$.
    Since $|\varphi|\leq C_\theta$ by Lemma~\ref{lem:cone}(3), a minimizing sequence of zero $\mu$-mean is bounded in $W^{1,2}$ by \cite[Corollary~1]{Fuj22}, applied first on concentric smaller balls and then by exhaustion. Weak compactness gives a minimizer, smooth in $B(x,R)$ by interior elliptic regularity.

    We claim that
    \[
        \sup_{B\left(x,\frac{3R}{4}\right)}\left|\omega-\d F\right|\leq C_\theta\left(R^{-\frac{n}{2}}D\left(x,R\right)+R^2\lambda\right),
    \]
    with $C$ in place of $C_\theta$ for $\varphi=0$.

    To see the claim, let $\eta=\omega-\d F$ and $\d \nu=e^{-\varphi}\d \mu$.
    Since $\delta_\nu\eta=0$ and
    $\delta_g\left(u^{-\frac{2\gamma}{n-1}}\d \omega\right)
    =\lambda\omega$, we have
    \[
        \delta_\nu\left(e^{\frac{2f}{n-1}}\d \eta\right)
        =\lambda\omega+e^{\frac{2f}{n-1}}\iota_{\nabla\varphi}\d \eta.
    \]
    Multiplying the Bochner identity in the proof of
    Lemma~\ref{weighted} by
    $\rho^2|\eta|^{2p-2}e^{\frac{2f}{n-1}}$, $p\geq1$,
    and completing the square as before, we obtain
    \begin{align*}
        &\quad\frac{1}{2}\int\left\langle
            \d \left(\rho^2|\eta|^{2p-2}\right),\d|\eta|^2
            \right\rangle e^{\frac{2f}{n-1}}\d \nu+c\int\rho^2|\eta|^{2p-2}
            \left(|\nabla\eta|^2+|\d f|^2|\eta|^2\right)\d \nu\\
        &\leq-\int\rho^2|\eta|^{2p-2}
            \nabla^2\varphi(\eta,\eta)e^{\frac{2f}{n-1}}\d \nu+C_\theta\int\rho^2\left(
            R^{-2}|\eta|^{2p}+\lambda|\omega||\eta|^{2p-1}
            \right)\d \nu,
    \end{align*}
    where we used $|\varphi|+R|\d \varphi|\leq C_\theta$
    and Young's inequality. Since $\delta_\nu\eta=0$,
    \begin{align*}
        &\quad-\int\rho^2|\eta|^{2p-2}
            \nabla^2\varphi(\eta,\eta)e^{\frac{2f}{n-1}}\d \nu\\
        &=\int\left\langle\d \varphi,
            \nabla_\eta\left(\rho^2|\eta|^{2p-2}
            e^{\frac{2f}{n-1}}\eta\right)\right\rangle\d \nu\\
        &\leq\frac{c}{2}\int\rho^2|\eta|^{2p-2}
            \left(|\nabla\eta|^2+|\d f|^2|\eta|^2\right)\d \nu
            +C_\theta p^2\int\left(|\d \rho|^2+
            \frac{\rho^2}{R^2}\right)|\eta|^{2p}\d \nu.
    \end{align*}
    Thus by Young's inequality,
    \[
        \int\left|\d \left(\rho|\eta|^p\right)\right|^2\d \mu
        \leq C_\theta p^4\int\left(
        \left(|\d \rho|^2+\frac{\rho^2}{R^2}\right)|\eta|^{2p}
        +\rho^2\lambda|\omega||\eta|^{2p-1}\right)\d \mu.
    \]
    The same estimate holds for $F=\varphi=0$ since $\delta_g\omega=0$. With $R=\overline{R}$ and $\lambda\leq1$, Moser iteration using \cite[Theorem~8]{Fuj22} gives
    \[
        \|\omega\|_\infty\leq C\|\omega\|_{L^2(g)}=C.
    \]
    Now
    \[
        \lambda|\omega||\eta|^{2p-1}
        \leq R^{-2}\left(|\eta|^{2p}+(R^2\lambda\|\omega\|_\infty)^{2p}\right).
    \]
    Applying Moser iteration again and using the minimality of $F$, we obtain
    \begin{align*}
            \sup_{B(x,\frac{3R}{4})}|\omega-\d F|
        &\leq C_\theta\left(R^{-\frac{n}{2}}
            \|\omega-\d F\|_{L^2(B(x,R),\tilde{g},\d \mu)}
            +R^2\lambda\right)\\
        &\leq C_\theta\left(R^{-\frac{n}{2}}D(x,R)+R^2\lambda\right).
    \end{align*}

    We now apply Lemma~\ref{weighted} with $\varphi=\frac{h}{\left(\theta R\right)^2}$ to compare $D\left(x,\theta R\right)$ with $D\left(x,R\right)$. We claim that for $0<R\leq\overline{R}$, $0<\theta<\frac{1}{4}$ and any integer $N\geq1$,
    \[
        D\left(x, \theta R\right)^2\leq \left(C_N \theta^{2N} + C_\theta \left(A_x\left(R\right)-A_x\left(2R\right)+R^4\right)^{\frac{1}{4}}\right)D\left(x, R\right)^2 + C_\theta R^2 \lambda.
    \]

    We may assume $A_x(R)-A_x(2R)+R^4$ is sufficiently small depending on $\theta$, since otherwise $D(x,\theta R)\leq D(x,R)$ suffices. By Lemma~\ref{lem:cone}(3),
    \[
        \left|h-\frac{r^2}{2}\right|\leq\frac{(\theta R)^2}{2}\quad\text{on }B(x,R).
    \]
    Thus $e^{-\varphi}\geq e^{-1}$ on $B(x,\theta R)$ and $e^{-\varphi}\leq e^{1/2}$ on $B(x,R)$. By minimality,
    \[
        \int_{B(x,R)}|\omega-\d F|^2 e^{-\varphi}\d \mu\leq e^{1/2}D(x,R)^2.
    \]
    Take $\rho$ supported in $B(x,\frac{3R}{4})$,
    equal to $1$ on $B(x,\frac{R}{2})$, with $R|\d \rho|\leq C$.
    By Lemma~\ref{lem:cone}, Lemma~\ref{weighted} and the preceding interior
    estimate,
    \begin{align*}
        &\quad  D(x,\theta R)^2 \\
        &\leq C\int\rho^{2N}|\omega-\d F|^2e^{-\varphi}\d \mu\\
        &\leq C_N\theta^{2N}\int|\omega-\d F|^2e^{-\varphi}\d \mu
            +C\theta^2R^2\int_M|\d \omega|^2\d \mu\\
        &\quad +C\int\rho^{2N}\left(|\nabla^2h-\tilde{g}|
            +|\d f||\d h|\right)|\omega-\d F|^2e^{-\varphi}\d \mu\\
        &\leq C_N\theta^{2N}D(x,R)^2+C\theta^2R^2\lambda+CR^n\left(A_x(R)-A_x(2R)+R^4\right)^{\frac{1}{4}}
            \sup_{B(x,\frac{3R}{4})}|\omega-\d F|^2\\
        &\leq\left(C_N\theta^{2N}
            +C_\theta\left(A_x(R)-A_x(2R)+R^4\right)^{\frac{1}{4}}\right)
            D(x,R)^2+C_\theta R^2\lambda,
    \end{align*}
    where in the second inequality we used
    \[
        C(\theta R)^2\left(|\d(\rho^N)|^2+\rho^{2N}\right)
        \leq\frac{1}{2}\rho^{2N}+C_N\theta^{2N}
    \]
    and absorbed the first term, and in the third inequality
    we used the minimality of $F$. In particular, $C_N$ is
    independent of $\theta$.

    Fix $p>\frac{n}{2}+\log_2K$, where $K$ is given by Lemma~\ref{lem:short-loops}. For any integer $N>p$, choose $0<\theta<\frac{1}{4}$ and then $0<\delta\leq\overline{R}^4$ sufficiently small that
    \[
        C_N\theta^{2N}+C_\theta \delta^{\frac{1}{4}}\leq \theta^{2p}.
    \]
    Since $2\theta<1$, the intervals $\left[\theta^j,2\theta^j\right]$ are disjoint. By the monotonicity of $A_x$,
    \[
        \sum^\infty_{j=0}\left(A_x\left(\theta^j\right)-A_x\left(2\theta^j\right)+\theta^{4j}\right)\leq C\left(n,H,\gamma\right).
    \]
    Hence there are at most $\left\lceil \frac{C\left(n,H,\gamma\right)}{\delta} \right\rceil$ indices $j$ such that
    \[
        A_x\left(\theta^j\right)-A_x\left(2\theta^j\right)+\theta^{4j}> \delta.
    \]
    We call the corresponding $\theta^j$ bad scales and the others good scales. For bad scales (in fact, for all scales), we always have $D\left(x, \theta R\right)\leq D\left(x, R\right)$ by definition. If $R$ is a good scale, then we further have
    \[
        D\left(x, \theta R\right)^2\leq \theta^{2p}D\left(x, R\right)^2 + C_\theta \lambda.
    \]
    Iterating over the good scales and using monotonicity of $D\left(x,R\right)$ on the bad scales, we obtain for all integers $k\geq1$,
    \begin{align*}
        D\left(x, \theta^k\right)^2&\leq \theta^{2p\left(k-\left\lceil \frac{C\left(n,H,\gamma\right)}{\delta}\right\rceil\right)}D\left(x, 1\right)^2 + C_\theta \lambda \sum^\infty_{j=0} \theta^{2pj}\\
        &\leq C_{\theta, p}\left(\theta^{2pk}+\lambda\right).
    \end{align*}
    Restoring the subscript $i$, we obtain
    \[
        \limsup_{i\to \infty} \sup_{x\in M_i} D_i\left(x, \theta^k\right)^2 \leq C_{\theta, p} \theta^{2pk}.
    \]
    We return to the integrals along short loops. For $t=\frac{\theta^k}{2}$ with $2t\leq\overline{R}$, let $\sigma$ be any loop in $M_i$ of length at most $t$ and $x=\sigma\left(0\right)$. Let $F_i$ be a minimizer in the definition of $D_i\left(x,2t\right)$. Since $\sigma\subset B_{\tilde{g}_i}\left(x,t\right)$ and $\int_\sigma\d F_i=0$, the interior estimate with $\varphi=0$ and $R=2t$ gives
    \[
        P_i\left(t\right)\leq C\left(t^{-\frac{n}{2}}\sup_{x\in M_i}D_i\left(x, 2t\right)+t^2\lambda_i\right),
    \]
    so
    \[
        \limsup_{i\to \infty} P_i\left(t\right) \leq C_{\theta, p} t^{p-\frac{n}{2}}.
    \]
    Finally, $\omega_i$ is coexact with respect to $g_i$ and $\ell_{\tilde{g}_i}\leq\ell_{g_i}$. By weighted volume comparison and $u_i\geq H^{-1}$, $\left|M_i\right|_{g_i}\leq C$. Thus by Lemmas~\ref{lem:rudd} and~\ref{lem:short-loops}, iterating the first inequality of Lemma~\ref{lem:short-loops} at most $\left\lceil\log_2\frac{\overline{R}}{t}\right\rceil$ times,
    \begin{align*}
        0<c&\leq\limsup_{i\to\infty}\frac{\left\|\omega_i\right\|_{L^2\left(g_i\right)}}{\sqrt{\left|M_i\right|_{g_i}}}
            \leq K\limsup_{i\to\infty}P_i\left(\overline{R}\right)\\
        &\leq Ct^{-\log_2 K}\limsup_{i\to\infty}P_i\left(t\right)
            \leq C_{\theta,p}t^{p-\frac{n}{2}-\log_2K}.
    \end{align*}
    Letting $k\to\infty$ gives a contradiction.
\end{proof}
\bibliographystyle{plain}
\bibliography{ref}
\end{document}